\documentclass[conference,formal]{IEEEtran}
\IEEEoverridecommandlockouts
\usepackage{cite}
\usepackage{amsmath,amssymb,amsfonts}
\usepackage{faktor}
\usepackage{bm}% bold math
\usepackage{algorithmic}
\usepackage{graphicx}
\usepackage{textcomp}
\usepackage{xcolor}
\usepackage{rotating, booktabs}
\usepackage{wallpaper}
\usepackage{amsmath}
\usepackage{amsthm}
\usepackage{amsfonts}
\usepackage{amssymb}
\usepackage{graphicx}
\usepackage{float}
\usepackage{subfigure}
\usepackage{makecell}
\usepackage{hyperref}
\usepackage{indentfirst}
\usepackage{comment}
\usepackage{mathrsfs}
\usepackage{diagbox}
\usepackage{enumerate}

\usepackage[flushleft]{threeparttable}

\newtheorem{definitionenv}{Definition}
\newtheorem{lemmaenv}[definitionenv]{Lemma}
\newtheorem{theoremenv}[definitionenv]{Theorem}
\newtheorem{corollaryenv}[definitionenv]{Corollary}
\newtheorem{propositionenv}[definitionenv]{Proposition}
\newtheorem{conjectureenv}[definitionenv]{Conjecture}
\newtheorem{remarkenv}[definitionenv]{Remark}
\newenvironment{remark}{\begin{remarkenv}\rm}{\end{remarkenv}}
\newcommand{\er}{\end{remark}}

\newtheorem{exampleenv}[definitionenv]{Example}
\newtheorem{app-lemmaenv}[section]{Lemma}

\newenvironment{lemma}{\begin{lemmaenv}\rm}{\end{lemmaenv}}
\newenvironment{theorem}{\begin{theoremenv}\rm}{\end{theoremenv}}
\newenvironment{corollary}{\begin{corollaryenv}\rm}{\end{corollaryenv}}

\newenvironment{proposition}{\begin{propositionenv}\rm}{\end{propositionenv}}

\newenvironment{app-lemma}{\begin{app-lemmaenv}\rm}{\end{app-lemmaenv}}

\theoremstyle{definition}

\usepackage[colorinlistoftodos,prependcaption]{todonotes}
\usepackage{xcolor}
\usepackage{xargs}

\newcommandx{\rednote}[2][1=]{\todo[inline,linecolor=red,backgroundcolor=red!25,bordercolor=red,#1]{#2}}
\newcommandx{\yellownote}[2][1=]{\todo[inline,linecolor=yellow,backgroundcolor=yellow!25,bordercolor=yellow,#1]{#2}}

\begin{document}

\title{Integer projections and capacity:\\ new upper bounds for binary codes\\
}
\author{
\IEEEauthorblockN{Pin-Chieh Tseng}
\IEEEauthorblockA{ {Institute of Communications Engineering}\\
\&  {Department of Applied Mathematics} \\
 {National Yang Ming Chiao Tung University}\\
Hsinchu 30010, Taiwan \\
pichtseng@gmail.com}
\and
\IEEEauthorblockN{Wei-Hsuan Yu}
\IEEEauthorblockA{ {Department of Mathematics} \\
 {National Central University}\\
Taoyuan 32001, Taiwan \\
whyu@math.ncu.edu.tw}
\and}

\maketitle

\begin{abstract}
%Let $A(n,d)$ be the largest size of a binary code of length $n$ and minimum distance at least $d$. We strengthen Delsarte's linear programming bound, for a fixed code size $M$, by two families of linear inequalities in the distance distribution $x=(x_0,\dots,x_n)$ of the code. The first family expresses integrality: for every $t$-dimensional subspace $W$, the codewords fall into the cosets of $W^{\perp}$ in integer numbers, so the number of ordered pairs of codewords in a common coset is at least $\frac{M^2+r(2^t-r)}{2^{t}}$, where $r=M \bmod 2^{t}$. Averaged over coordinate permutations, this becomes $\sum_{i}\kappa_{i}(W) x_{i} \geq \frac{M^2+r(2^t-r)}{2^{t}M}$, where $\kappa_{i}(W)$ is the proportion of weight-$i$ vectors that lie in $W^{\perp}$. The second family expresses capacity: the codewords that agree on $s$ fixed coordinates form a code of length $n-s$. This bounds the same kind of pair count from above and, in the extreme case, forces the code to be an orthogonal array. A column-generation search with exact rational Farkas certificates gives $A(17,4)\leq 3272$, $A(18,4) \leq 6543$, $A(19,4)\leq 13081$, $A(20,4)\leq 26162$, $A(21,4)\leq 43681$, $A(25,4)\leq 599173$, $A(26,4)\leq 1198346$, $A(27,4)\leq 2396638$, $A(22,6)\leq 6940$, $A(24,6)\leq 24100$, $A(26,6)\leq 84241$ and $A(28,6)\leq 291266$.
Let $A(n,d)$ be the largest size of a binary code of length $n$ and minimum distance at least $d$. We strengthen Delsarte's linear programming bound at a fixed code size $M$ by two families of linear inequalities in the distance distribution. Integrality inequalities use that the codewords fall into the cosets of a subspace in integer numbers; capacity inequalities use that the codewords agreeing on $s$ coordinates form a code of length $n-s$, and in the extreme case force the code to be an orthogonal array. A column-generation search over subspaces with exact rational Farkas certificates, together with the shortening bound, gives %$A(17,4)\leq 3272$, $A(18,4)\leq 6543$, 
$A(19,4)\leq 13081$, 
$A(20,4)\leq 26162$, %$A(21,4)\leq 43681$, 
$A(25,4)\leq 599173$, $A(26,4)\leq 1198346$, 
$A(27,4)\leq 2396638$, %$A(22,6)\leq 6940$, 
$A(24,6)\leq 24100$ and $A(26,6)\leq 84241$.% and $A(28,6)\leq 291266$.
\end{abstract}

%\noindent\textbf{Keywords:} binary codes; upper bounds; Delsarte linear programming bound; distance distribution.

%\noindent\textbf{MSC 2020:} 94B65, 94B25, 05B15, 90C05.

\section{Introduction}\label{sec:intro}

A binary code of length $n$ is a subset $C \subset \mathbb{F}_{2}^n$; its minimum distance is the smallest Hamming distance between two distinct codewords. Let $A(n,d)$ denote the largest size of a code of length $n$ and minimum distance at least $d$. Exact values of $A(n,d)$ are known only for small $n$, and most of what is known for moderate lengths ($n\leq 28$, say) comes from Delsarte's linear programming (LP) bound~\cite{Del73} and its strengthenings: additional linear inequalities that hold for codes~\cite{BBMOS78,Bes80,MEL02,MEL07}, and semidefinite programming (SDP) bounds based on triples and quadruples of codewords~\cite{Sch05,GMS12,TLY23}. The current records are collected in Brouwer's Table~\cite{Br}; see also~\cite{AVZ01}.

The variables of Delsarte's LP are the numbers
\[
x_i=\frac1M\,\lvert\{(u,v)\in C^2:\ d(u,v)=i\} \rvert,
\]
for $0\leq i\leq n$, the \emph{distance distribution} of a code $C$ of size $M$ (the weight distribution when $C$ is linear). The LP regards $x$ as a vector of nonnegative real numbers. A code of size $M$, however, is a set of $M$ points, and each of its projections distributes these $M$ points among finitely many cells. In this paper we turn two consequences of this simple fact into linear inequalities in $x$.

Let $W\subset \mathbb{F}_{2}^{n}$ be a subspace of dimension $t$. The codewords fall into the $2^{t}$ cosets of $W^{\perp}$ in integer numbers that sum to $M$, so the number of ordered pairs of codewords in a common coset is at least its smallest integer value,
\[
\lvert \{(u,v)\in C^2:\ u+v\in W^{\perp}\} \rvert \geq \frac{M^{2}+r(2^{t}-r)}{2^{t}},
\]
where $r\equiv M \pmod {2^{t}}$ (Theorem~\ref{thm:int}). In terms of the Walsh coefficients $S_{a}=\sum_{u\in C}(-1)^{a \cdot u}$, this reads $\sum_{0 \neq a\in W} S_{a}^{2} \geq r(2^t-r)$. The right-hand side does not depend on the minimum distance, and the excess over the real value $\frac{M^{2}}{2^{t}}$ vanishes exactly when $2^{t}$ divides $M$. Averaging over coordinate permutations turns it into a linear inequality in $x$ (Corollary~\ref{cor:sym}),
\[
\sum_{i=0}^n\kappa_{i}(W) x_{i} \geq \frac{M^{2}+r(2^{t}-r)}{2^{t}M},
\]
where
\[
\kappa_{i}(W)= \frac{\lvert \{z\in W^{\perp}:\ {\rm wt}(z)=i\}\rvert}{\binom{n}{i}}.
\]
That is, a cutting plane for Delsarte's LP at the fixed size $M$.

If $J$ is a set of $s$ coordinates, the codewords with a prescribed restriction to $J$ form, after deleting $J$, a code of length $n-s$ and minimum distance at least $d$; hence there are at most $A(n-s,d)$ of them. This bounds the number of pairs of codewords that agree on $J$ from above (Theorem~\ref{thm:capacity}). When $M=2^{s}A(n-s,d)$, the shortening bound is attained with equality and the code must be an orthogonal array of strength $s$ (Corollary~\ref{cor:balance}); for $s=1$, this says that the average distance between codewords is exactly $\frac{n}{2}$. For codes with only even weights this can contradict parity (Corollary~\ref{cor:parity}).

Both families of inequalities hold for nonlinear codes. Our main result is the following.

\begin{theorem}\label{thm:main}
%The following upper bounds hold:
%\[
%\begin{aligned}
%&A(17,4)\leq 3272, &  &A(18,4)   \leq 6543,\\ 
%& A(19,4) \leq 13081, & &A(20,4)\leq 26162,\\
%&A(21,4)  \leq 43681, &  &A(25,4)\leq 599173,\\
%&A(26,4)\leq 1198346, &  &A(27,4)\leq 2396638, \\
%&A(22,6)\leq 6940, &  &A(24,6)\leq 24100, \\
%&A(26,6)\leq 84241, &  &A(28,6)\leq 291266.
%\end{aligned}
%\]
For every $(n,d)$ in Table~\ref{tab:main}, $A(n,d)$ is at most the value in the column ``new''.
\end{theorem}

\begin{table}[t]
\caption{Upper bounds on $A(n,d)$. Previous bounds are those listed in~\cite{Br} on 3~December~2026. \cite{CZL26}: values reported in the preprint~\cite{CZL26} that has not been peer reviewed;
LP: Delsarte's LP with row~iv. $^\dagger$: by shortening.}\label{tab:main}
\label{tab:main}
\centering
\begin{tabular}{lrrrr}
\hline
$(n,d)$ & Previous & \cite{CZL26} & new & LP \\
\hline
$(17,4)$ & $3276$    & $3272$    & $3272$                 & $3276.80$ \\
$(18,4)$ & $6551$~\cite{TLY23}    & $6543$    & $6543$                 & $6553.60$ \\
$(19,4)$ & $13102$   & $13085$   & $13081$                & $13107.20$ \\
$(20,4)$ & $26168$~\cite{Haa08}   & --      & $26162^\dagger$      & $26214.40$ \\
$(21,4)$ & $43688$~\cite{MEL02}   & $43681$   & $43681$                & $43690.67$ \\
$(25,4)$ & $599184$~\cite{MEL02}  & $599174$  & $599173$               & $599186.29$ \\
$(26,4)$ & $1198368$ & $1198348$ & $1198346^\dagger$    & $1198372.57$ \\
$(27,4)$ & $2396736$ & $2396695$ & $2396638$              & $2396745.14$ \\
$(22,6)$ & $6941$~\cite{AVZ01}    & $6939$    & $6939$                 & $6943.70$ \\
$(24,6)$ & $24106$   & $24102$   & $24100$                & $24107.89$ \\
$(26,6)$ & $84260$~\cite{MEL02}   & $84243$   & $84241$                & $84260.57$ \\
$(28,6)$ & $291269$  & $291265$  & $291266$               & $291271.11$ \\
\hline
\end{tabular}
\end{table}

All twelve bounds improve those in~\cite{Br}; for instance, $A(18,4)\leq 6543$ improves the SDP bound $6551$ of~\cite{TLY23} by $8$, and the same value is reported in~\cite{CZL26}. The bounds for $(19,4)$, $(25,4)$, $(27,4)$, $(24,6)$, $(26,6)$, and by shortening $(20,4)$ and $(26,4)$, are also below the values reported in~\cite{CZL26}. The ten directly certified bounds were found by a column-generation search over subspaces $W$ (Section~\ref{sec:lp}), and each with an exact rational Farkas certificate. At every excluded size the LP without the integrality inequalities is feasible, so these inequalities are indispensable. The bounds for $A(20,4)$ and $A(26,4)$ follow by the shortening bound $A(n,d)\leq 2A(n-1,d)$.

%Together with the recent constructions of Milshtein~\cite{Mil26} (Section~\ref{sec:rigid}), Theorem~\ref{thm:main} gives
%\[
%\begin{array}{ll}
%3072\leq A(17,4)\leq 3272, & 6144\leq A(18,4)\leq 6543,\\
%12288\leq A(19,4)\leq 13081, & 24576\leq A(20,4)\leq 26162.
%\end{array}
%\]
%In Section~\ref{sec:rigid} we also show that a code of length $18$ and minimum distance $4$ with more than $6144$ words must miss at least $87$ words of the $6144$-word code obtained from~\cite{Mil26}, provided that every even-weight vector outside this code is at distance $2$ from at least $7$ of its words. The proof combines a red--blue counting argument with the edge-isoperimetric inequality of the hypercube~\cite{Har64,Har76}.

This paper is organized as follows. We give a quick introduction for the classical coding theory and fix the notation in Section~\ref{sec:prelim}. Sections~\ref{sec:int} and~\ref{sec:cap} provide the integrality and capacity inequalities. Section~\ref{sec:lp} assembles them into a linear program $P(n,d,M)$ and describes certificates, the search for subspaces and the checks we ran. Section~\ref{sec:comp} gives the computational results. In Section~\ref{sec:concl}, we give some open directions and discussion.

\section{Preliminaries}\label{sec:prelim}

\subsection{Codes}
We write $[n]=\{1,\dots,n\}$, ${\rm wt}(u)$ for the Hamming weight of $u\in\mathbb{F}_{2}^{n}$, $d(u,v)={\rm wt}(u+v)$, $a\cdot u=\sum_{i}a_{i}u_{i} \in \mathbb{F}_{2}$, $e_{j}$ for the unit vectors, $\mathbf{1}$ for the all-ones vector, $E_{n}=\{u\in\mathbb{F}_{2}^{n} : {\rm wt}(u)\text{ is even}\}$, and $\delta_{i,j}$ for the Kronecker delta, which is $1$ if $i=j$ and $0$ otherwise (its indices may be integers or vectors). A code $C\subset E_n$ is called \emph{even}. Throughout, $M=\lvert C \rvert$, $d\geq 4$ is even,
\[
e=\frac{d}{2}-1,\quad m = \left\lfloor \frac{n}{2} \right\rfloor .
\]
A subspace $W\subset\mathbb{F}_{2}^n$ is regarded as a linear code with dual $W^{\perp}=\{z: a\cdot z=0\text{ for all }a\in W\}$; we write $\omega_k(W)=\lvert \{a\in W:{\rm wt}(a)=k\} \rvert$ for its weight distribution.

\begin{lemma}\cite{MS77}\label{lem:even}
Let $d$ be even.
\begin{enumerate}
\item[i] $A(n,d)=A(n-1,d-1)$.
\item[ii] Every code of length $n$ and minimum distance at least $d$ can be transformed into an even code of the same length, size and minimum distance at least $d$.
\item[iii] $A(n,d)\leq 2A(n-1,d)$.
\end{enumerate}
\end{lemma}

%\begin{proof}
%For (b), delete the last coordinate (this is injective because $d\geq 2$, and distances drop by at most one) and append an overall parity bit; distances become even and at least $d-1$, hence at least $d$. Part (a) is the same construction read in both directions. For (c), the codewords with last coordinate $b\in\mathbb{F}_{2}$ form, after deleting that coordinate, a code of length $n-1$ and minimum distance at least $d$.
%\end{proof}

\begin{remark}\label{rem:subcode}
If $A(n,d)\geq M$, then there is an even code $C\subset E_n$ with exactly $M$ words and minimum distance at least $d$ (take $M$ words of an even code of maximal size). Hence, to prove $A(n,d)\leq M-1$, it suffices to show that no even code of size exactly $M$ exists. All bounds in this paper are proved this way.
\end{remark}

\subsection{The distance distribution and its dual}

For $0\leq k,i\leq n$ let $K_{k}(i)=\sum_{j}(-1)^{j}\binom{i}{j}\binom{n-i}{k-j}$ be the Krawtchouk polynomials, i.e.\ the coefficient of $z^{k}$ in $(1-z)^i(1+z)^{n-i}$. For every $a$ of weight $i$ one has $\sum_{{\rm wt}(z)=k}(-1)^{a\cdot z}=K_k(i)$, and~\cite[Ch.~5]{MS77}
\begin{equation}\label{eq:kraw}
\begin{aligned}
    &\binom{n}{i} K_{k}(i)=\binom{n}{k} K_{i}(k),\quad K_{k}(n-i)=(-1)^{k}K_{k}(i),\\
    &K_{n-k}(i)=(-1)^iK_{k}(i),
\end{aligned}
\end{equation}
together with $K_{0}(i)=1$, $K_{2}(i)=\frac{1}{2}\left((n-2i)^2-n\right)$ and $\sum_{k}K_{i}(k)K_{k}(j)=2^{n}\delta_{i,j}$.

Let $C$ be a code of size $M$. Its \emph{distance distribution} $x=(x_0,\dots,x_n)$ is
\begin{equation}\label{eq:x}
x_i=\frac{1}{M} \lvert \{(u,v)\in C^2:\ d(u,v)=i\} \rvert,
\end{equation}
so that $x_0=1$, $x_{i}\geq 0$, $\sum_{i}x_{i}=M$, $x_{i}=0$ for $1\leq i\leq d-1$, and $Mx_{i}$ is an even integer for $i\geq 1$. Its \emph{dual distribution} $y=(y_{0},\dots,y_{n})$ is
\begin{equation}\label{eq:y}
y_{k}=\frac{1}{M}\sum_{i=0}^{n}K_{k}(i) x_{i};
\end{equation}
in particular $y_{0}=1$ and $\sum_{k}y_{k}=\frac{2^{n}}{M}$. The \emph{Walsh coefficients} of $C$ are $S_{a}=\sum_{u\in C}(-1)^{a\cdot u}$ ($a\in\mathbb{F}_{2}^{n}$), so $S_{0}=M$ and $S_{a} \equiv M\pmod 2$; this is Fourier analysis on $\mathbb{F}_{2}^{n}$ (see, e.g.,~\cite{ODo14}). We call
\[
Y_k=\sum_{{\rm wt}(a)=k}S_a^2
\]
the \emph{Walsh energy} at weight $k$; it is a nonnegative integer.

\begin{lemma}\label{lem:energy}
$Y_k=M^2y_{k}$ for $0\leq k\leq n$. In particular $y_k\geq 0$.
\end{lemma}

%\begin{proof}
%$S_a^2=\sum_{u,v\in C}(-1)^{a\cdot(u+v)}$, so $\sum_{{\rm wt}(a)=k}S_a^2=\sum_{u,v\in C}K_k(d(u,v))=M\sum_ix_iK_k(i)=M^2y_k$.
%\end{proof}

The inequalities $y_{k}\geq 0$ are Delsarte's inequalities~\cite{Del73}. %Statements will be written in $x$ or $y$, and hand computations in the integers $Y_k$.

%\subsection{Even codes, folding and templates}
%If $C$ is even, then $x_i=0$ for odd $i$, and~\eqref{eq:kraw} gives
%\begin{equation}\label{eq:sym-y}
%y_{n-k}=y_{k}
%\end{equation}
%for $0\leq k\leq n$, in particular $y_{n}=y_{0}=1$. Equivalently $S_{a+\mathbf{1}}=S_a$. Put $\theta_k=1$ for $k<n/2$, $\theta_{n/2}=\tfrac12$ (if $n$ is even), and $h_k=\theta_k\binom{n}{k}$. For an even code only $y_{1},\dots,y_{m}$ are free, and for every vector $\lambda$ with $\lambda_{n-k}=\lambda_k$,
%\begin{equation}\label{eq:fold}
%\sum_{k=0}^n\lambda_ky_k=2\lambda_0+2\sum_{k=1}^m\theta_k\lambda_ky_k .
%\end{equation}
%We shall often use the following weighted form of~\eqref{eq:y}. For real numbers $c_j$, $j$ even, put $\lambda_k=\sum_jc_jK_j(k)$; then $\lambda_{n-k}=\lambda_k$, and by~\eqref{eq:y}, \eqref{eq:fold} and Lemma~\ref{lem:energy},
%\begin{equation}\label{eq:template}
%T:=\sum_{k=1}^{m}\theta_{k}\lambda_{k} Y_{k} = 2^{n-1}M\sum_{j}c_{j}x_{j}-\lambda_{0}M^2 .
%\end{equation}
%Here $\lambda_k$ is the eigenvalue of $L=\sum_{j}c_{j}A_{j}$ on the characters of weight $k$, where $A_{j}$ is the distance-$j$ adjacency matrix of the cube, and $M\sum_{j}c_{j}x_{j}=\langle 1_{C},L 1_{C}\rangle$. An upper bound on $\sum_{j}c_{j}x_{j}$ from the structure of the code becomes an upper bound on $T$; lower bounds on $T$ will come from Sections~\ref{sec:int} and~\ref{sec:cap}.

\subsection{Delsarte's LP and the antipodal inequality}
If $C$ is even, then $x_i=0$ for odd $i$, and~\eqref{eq:kraw} gives
\begin{equation}\label{eq:sym-y}
y_{n-k}=y_{k}.
\end{equation}
Fix $n$, an even $d\geq 4$, and $M$, and let $D=\{i\text{ even}:\ d\leq i\leq n\}$ be the set of admissible distances. Every even code of size $M$ and minimum distance at least $d$ satisfies
\begin{equation}\label{eq:delsarteLP}
\begin{aligned}
    &x_0=1,\quad x_i\geq 0\ (i\in D),\quad x_i=0\ (i\notin D\cup\{0\}),\\
    &\sum_ix_i=M,\quad \sum_iK_k(i)x_i\geq 0\ (1\leq k\leq m).
\end{aligned}
\end{equation}
These constraints are linear in $x$ and the size is $\sum_{i}x_{i}$, so the feasible sizes form an interval $[1,L^{*}]$, and $L^{*}$ is Delsarte's bound for even codes. We add the following classical type of constraint (cf.~\cite{BBMOS78,Bes80}).

\begin{lemma}[antipodal matching]\label{lem:antipodal}
Let $C\subset E_{n}$ have minimum distance at least $d$, where $d\geq 4$ is even. For every $u\in C$, there is at most one $v\in C$ with $d(u,v)\geq n-e$. Consequently
\begin{equation}\label{eq:antipodal}
\sum_{i\geq n-e}x_i\leq 1-\frac{M \pmod 2}{M}.
\end{equation}
\end{lemma}

%\begin{proof}
%If $v\neq v'$ both satisfy $d(u,v),d(u,v')\geq n-e$, then $d(v,u+\mathbf{1})=n-d(u,v)\leq e$ and likewise for $v'$, so $d(v,v')\leq 2e=d-2$, a contradiction. Hence the pairs $\{u,v\}$ with $d(u,v)\geq n-e$ form a matching on $C$. The number $M\sum_{i\geq n-e}x_i$ counts ordered pairs, i.e. matched codewords; it is even and at most $M$.
%\end{proof}

\section{Integrality}\label{sec:int}

For $M\geq 0$ and $t\geq 1$ let
\[
\rho_t(M)=r\,(2^{t}-r),
\]
where $r\equiv M\pmod {2^{t}}$. Let $W\subset \mathbb{F}_{2}^{n}$ be a subspace of dimension $t$ with basis $a_{1},\dots,a_{t}$, and $\pi_W(u)=(a_{1}\cdot u,\dots,a_{t}\cdot u)\in\mathbb{F}_{2}^{t}$. The fibers of $\pi_{W}$, which we call \emph{cells}, are the cosets of $W^{\perp}$. For a code $C$ write $m_c$ for the number of codewords in the cell $c\in\mathbb{F}_{2}^t$ and
\[
P_W(C)=\lvert\{(u,v)\in C^2:\ u+v\in W^\perp\}\rvert=\sum_{c\in\mathbb{F}_{2}^{t}}m_{c}^2,
\]
the number of ordered pairs of codewords in a common cell.

\begin{lemma}\label{lem:pairs}
$\sum_{a\in W}S_a^2=2^t P_W(C)$.
\end{lemma}

%\begin{proof}
%Since $\sum_{a\in W}(-1)^{a\cdot z}$ equals $2^t$ if $z\in W^\perp$ and $0$ otherwise,
%$\sum_{a\in W}S_a^2=\sum_{u,v\in C}\sum_{a\in W}(-1)^{a\cdot(u+v)}=2^tP_W(C)$.
%\end{proof}

%\begin{proof}
%Write $a=\sum_jb_ja_j$ with $b\in\mathbb{F}_{2}^t$. Then $a\cdot z=b\cdot\pi_W(z)$, so
%\[
%\sum_{a\in W}(-1)^{a\cdot z}=\sum_{b\in\mathbb{F}_{2}^t}(-1)^{b\cdot\pi_W(z)}=2^t\,\delta_{\pi_W(z),0}
%\]
%with $z\in\mathbb{F}_{2}^n$. Since $\pi_W$ is linear, $\pi_W(u+v)=0$ exactly when $\pi_W(u)=\pi_W(v)$, that is, when $u$ and $v$ lie in the same cell. Hence
%\[
%\begin{aligned}
%    \sum_{a\in W}S_a^2&=\sum_{u,v\in C}\,\sum_{a\in W}(-1)^{a\cdot(u+v)}\\
%    &=2^t\sum_{u,v\in C}\delta_{\pi_W(u),\pi_W(v)}=2^tP_W(C).
%\end{aligned}
%\]
%\end{proof}

\begin{theorem}[integer projection inequality]\label{thm:int}
Let $C\subset\mathbb{F}_{2}^n$ with $\lvert C\rvert = M$, and let $W\subset\mathbb{F}_{2}^{n}$ be a subspace of dimension $t$. Then
\begin{equation}\label{eq:int}
P_{W}(C) \geq \frac{M^{2}+\rho_{t}(M)}{2^{t}},
\end{equation}
with equality if and only if the numbers of codewords in any two cells differ by at most one.
\end{theorem}

\begin{proof}
%Let $m_{c}$ be nonnegative integers with $\sum_{c}m_{c}=M$. If $m_c\geq m_{c'}+2$ for some $c,c'$, moving one codeword from $c$ to $c'$ lowers $\sum m_c^2$ by $2(m_c-m_{c'}-1)>0$. Hence $\sum m_c^2$ is minimal exactly when any two of the $m_c$ differ by at most one.

%Write $M=2^{t}q+r$ with $q=\lfloor \frac{M}{2^{t}}\rfloor$ and $0\leq r < 2^{t}$. Suppose that any two of the $m_c$ differ by at most one, and let $q'=\min_{c}m_{c}$. Then every $m_{c}$ is $q'$ or $q'+1$. If $k$ of them equal $q'+1$, then $M=2^{t}q'+k$, and $0\leq k<2^{t}$ because some cell contains exactly $q'$ codewords. Hence $q'=q$ and $k=r$: $r$ cells contain $q+1$ codewords and the other $2^t-r$ cells contain $q$. Therefore,
%\[
%\sum_{c}m_{c}^{2}=r(q+1)^2+(2^t-r) q^2=2^tq^2+2rq+r,
%\]
%with $M^2=(2^tq+r)^2$. Moreover, substituting these two expressions gives
%\[
%\begin{aligned}
%2^{t} \sum_{c} m_{c}^{2}-M^{2}&=2^{t}\left(2^{t}q^{2}+2rq+r\right)-(2^{t}q+r)^{2}\\
%&=2^{t}r-r^{2}=r(2^{t}-r).
%\end{aligned}
%\]
%Thus the minimum of $2^{t}\sum_{c}m_{c}^{2}-M^{2}$ is $\rho_{t}(M)$, attained exactly in the case just described. Since $P_{W}(C)=\sum_{c}m_{c}^{2}$, dividing by $2^{t}$ gives the first form of~\eqref{eq:int}, together with the condition for equality.
If $m_c\geq m_{c'}+2$, moving one codeword from cell $c$ to cell $c'$ lowers $\sum_c m_c^2$ by $2(m_c-m_{c'}-1)>0$, so $\sum_c m_c^2$ is minimal exactly when any two cell sizes differ by at most one.
Writing $M=2^tq+r$ with $0\leq r<2^t$, such a distribution must have $r$ cells of size $q+1$ and $2^t-r$ cells of size $q$.
For it, $2^t\sum_c m_c^2-M^2=2^t\left(2^tq^2+2rq+r\right)-(2^tq+r)^2=r(2^t-r)=\rho_t(M)$, and since $P_W(C)=\sum_c m_c^2$, dividing by $2^t$ gives~\eqref{eq:int} together with the condition for equality.
\end{proof}

\begin{remark}\label{rem:int}\leavevmode
\begin{enumerate}
\item[i] For $t=1$, the theorem says $S_{a}^{2}\geq 1$ for $a\neq 0$ when $M$ is odd, which is also clear from $S_a\equiv M\pmod 2$.
\item[ii] $\rho_t(M)=0$ if and only if $2^t\mid M$; only dimensions $t>v_2(M)$, where $v_2$ is the $2$-adic valuation, carry information.
\item[iii] $\rho_t(M)$ depends only on $M$ and $t$, not on $d$ or on the code. If the $m_c$ were allowed to be real, the bound would be $P_W(C)\geq \frac{M^{2}}{2^{t}}$. In this sense~\eqref{eq:int} is information that a real relaxation, such as Delsarte's LP, does not see.
\end{enumerate}
\end{remark}

Delsarte's LP sees only the distance distribution, which is invariant under coordinate permutations, so we average~\eqref{eq:int} over them. For $\sigma \in S_n$ acting on coordinates, $(\sigma W)^{\perp}=\sigma(W^{\perp})$. Put
\[
\kappa_{i}(W)=\frac{\omega_{i}(W^{\perp})}{\binom{n}{i}},
\]
for $0\leq i\leq n$, the probability that a uniformly random vector of weight $i$ lies in $W^{\perp}$.

\begin{lemma}[averaging]\label{lem:average}
For every code $C$ of size $M$ and every subspace $W$ of dimension $t$,
\[
\frac1{n!}\sum_{\sigma\in S_n}P_{\sigma W}(C)= M\sum_{i=0}^{n}\kappa_i(W) x_i.% = \frac{M^2}{2^t}\sum_{k=0}^n\frac{\omega_k(W)}{\binom nk} y_k .
\]
\end{lemma}

%\begin{proof}
%For a fixed $z$ of weight $i$ and a uniform $\sigma\in S_n$, the vector $\sigma^{-1}z$ is uniform among the vectors of weight $i$,
%so $\Pr_\sigma\bigl(z\in(\sigma W)^\perp\bigr)=\Pr_\sigma\bigl(\sigma^{-1}z\in W^\perp\bigr)=\kappa_i(W)$.
%Summing over $z=u+v$ with $u,v\in C$ gives $\frac{1}{n!}\sum_\sigma P_{\sigma W}(C)=\sum_{u,v}\kappa_{d(u,v)}(W)=M\sum_i\kappa_i(W)x_i$.
%\end{proof}

%\begin{proof}
%A pair $(u,v)$ with $d(u,v)=i$ is counted in $P_{\sigma W}(C)$ exactly when $\sigma^{-1}(u+v)\in W^{\perp}$. As $\sigma$ runs over $S_n$, $\sigma^{-1}(u+v)$ is uniformly distributed on the vectors of weight $i$, so the pair contributes $\kappa_{i}(W)$ on average; there are $Mx_i$ such pairs. For the second expression, average Lemma~\ref{lem:pairs} for $\sigma W$: the mean of $S_{\sigma(a)}^2$ over $\sigma$ is 
%\[
%\frac{Y_{{\rm wt}(a)}}{\binom{n}{{\rm wt}(a)}}=\frac{M^2y_{{\rm wt}(a)}}{\binom{n}{{\rm wt}(a)}}
%\]
%by Lemma~\ref{lem:energy}, and summing over $a\in W$ gives $\frac{M^2\sum_k\omega_k(W)y_k}{\binom{n}{k}}$.
%\end{proof}

%The equality of the two right-hand sides is the MacWilliams identity for $W$ combined with~\eqref{eq:y}.

\begin{corollary}[symmetrized integrality]\label{cor:sym}
For every code $C$ of size $M$ and every subspace $W$ of dimension $t$,
\begin{align}
&\sum_{i=0}^n\kappa_i(W) x_i \geq \frac{M^2+\rho_t(M)}{2^tM}. \label{eq:symx}
%&\sum_{k=1}^n\frac{\omega_k(W)}{\binom nk} y_k \geq \frac{\rho_t(M)}{M^2}. \label{eq:symy}
\end{align}
%If $C$ is even and $\mathbf{1}\notin W$, then~\eqref{eq:symy} can be written as
%\begin{equation}\label{eq:sym}
%\sum_{k=1}^m\frac{a_k(W)}{\binom nk} Y_k \geq \rho_t(M),
%\end{equation}
%where 
%\begin{equation*}
%    a_k(W)=\begin{cases}\omega_k(W)+\omega_{n-k}(W),&k<\frac{n}{2},\\ \omega_{n/2}(W),&k=\frac{n}{2}.\end{cases}
%\end{equation*}
\end{corollary}

%\begin{proof}
%Apply Theorem~\ref{thm:int} to every $\sigma W$, average using Lemma~\ref{lem:average}, and divide by $M$.
%\end{proof}

\begin{remark}
    Corollary~\ref{cor:sym} is equivalent to \cite[Theorem~3]{CZL26}; we obtained it independently.
\end{remark}

%\begin{proof}
%Apply Theorem~\ref{thm:int} to $\sigma W$ for every $\sigma$, average, and use Lemma~\ref{lem:average}. For~\eqref{eq:symy}, the term $k=0$ of Lemma~\ref{lem:average} equals $M^2/2^t$ because $\omega_0(W)=y_0=1$; subtract it. For~\eqref{eq:sym}, multiply~\eqref{eq:symy} by $M^2$ and use~\eqref{eq:sym-y}, $\binom n{n-k}=\binom nk$ and $\omega_n(W)=0$.
%\end{proof}

\begin{remark}\label{rem:sym}\leavevmode
\begin{enumerate}
\item[i] With real cells, the same argument gives $\sum_{i}\kappa_{i}(W)x_{i}\geq \frac{M}{2^{t}}$, which already follows from $y\geq 0$. The cut~\eqref{eq:symx} raises the right-hand side by exactly $\frac{\rho_t(M)}{2^{t}M}$.
\item[ii] Only the weight distribution of $W$ (equivalently, of $W^\perp$) enters. For the unit subspace $\langle e_{1},\dots,e_{t}\rangle$, $\kappa_{i}=\frac{\binom{n-t}{i}}{\binom{n}{i}}$ and $\omega_{k}=\binom{t}{k}$. In the search of Section~\ref{sec:lp}, subspaces whose weights avoid those $k$ where an LP solution has large $y_{k}$ give violated inequalities.
\item[iii] The forms~\eqref{eq:symx} need no condition on $W$. 
\end{enumerate}
\end{remark}

\section{Capacity, balance and parity}\label{sec:cap}

For a set $J$ of $s$ coordinates, let $W_{J}={\rm Span}\{e_j:j\in J\}$. The cells of $W_{J}$ are the patterns $u_{J} \in \mathbb{F}_{2}^{J}$, and $W_{J}^{\perp}$ consists of the vectors that vanish on $J$, so
\[
\kappa_{i}(W_J)=\frac{\binom{n-s}{i}}{\binom{n}{i}}, \quad \omega_{k}(W_J)=\binom{s}{k} .
\]

\begin{theorem}[capacity inequality]\label{thm:capacity}
Let $C\subset\mathbb{F}_{2}^{n}$ have minimum distance at least $d$ and $\lvert C\rvert = M$. Let $1\leq s< \frac{n}{2}$ and let $U\geq A(n-s,d)$ be an integer with $M\leq 2^{s}U$. Put $q=\lfloor \frac{M}{U}\rfloor$ and $\Phi_s(M)=qU^{2}+(M-qU)^{2}$. Then
\begin{equation}\label{eq:capacity}
\sum_{i=0}^n\frac{\binom{n-s}{i}}{\binom{n}{i}} x_{i} \leq \frac{\Phi_{s}(M)}{M}.
\end{equation}
\end{theorem}

\begin{proof}
Fix $J$. The codewords with a given pattern $c\in\mathbb{F}_2^J$ form, after deleting $J$, a code of length $n-s$ and minimum distance at least $d$,
so $0\leq m_c\leq U$, and $\sum_c m_c=M$.
If $0<m_c\leq m_{c'}<U$, moving one codeword from $c$ to $c'$ raises $\sum_c m_c^2$ by $2(m_{c'}-m_c+1)>0$;
so at a maximum at most one $m_c$ lies strictly between $0$ and $U$, which forces $q$ cells of size $U$, one of size $M-qU$, and the rest empty.
Hence $P_{W_J}(C)\leq\Phi_s(M)$, and averaging over $J$ by Lemma~\ref{lem:average} with $\kappa_i(W_J)=\frac{\binom{n-s}{i}}{\binom{n}{i}}$ gives~\eqref{eq:capacity}.
\end{proof}

%\begin{proof}
%Fix $J$ with $|J|=s$, and let $C_c=\{u\in C:u_J=c\}$ for $c\in\mathbb{F}_{2}^J$. Two distinct words of $C_c$ agree on $J$ and therefore differ in at least $d$ positions outside $J$; deleting the coordinates in $J$ maps $C_c$ injectively onto a code of length $n-s$ and minimum distance at least $d$. Hence $0\leq|C_c|\leq U$, and $\sum_c|C_c|=M$.

%The function $\sum_cm_c^2$ is convex, so its maximum on the polytope $\{m\in\mathbb{R}^{2^s}:0\leq m_c\leq U,\ \sum_cm_c=M\}$ (nonempty because $M\leq 2^sU$) is attained at a vertex. At a vertex at least $2^s-1$ coordinates equal $0$ or $U$, so a vertex consists, up to order, of $q$ entries $U$, one entry $M-qU$ and zeros. Therefore $P_{W_J}(C)=\sum_c|C_c|^2\leq\Phi_s(M)$ for every $J$. Averaging over $J$ (equivalently over $\sigma\in S_n$) and applying Lemma~\ref{lem:average} gives both forms.
%\end{proof}

\begin{corollary}[balance]\label{cor:balance}
Let $C\subset\mathbb{F}_{2}^{n}$ have minimum distance at least $d$ and $\lvert C\rvert =2^{s}U$ with $U\geq A(n-s,d)$. Then for every set $J$ of $s$ coordinates each pattern $c\in\mathbb{F}_{2}^{J}$ occurs in exactly $U$ codewords, i.e. $C$ is an orthogonal array of strength $s$~\cite{HSS99}. Equivalently, $S_{a}=0$ whenever $1\leq {\rm wt}(a)\leq s$, i.e. $y_{1}=\dots=y_{s}=0$, and~\eqref{eq:capacity} holds with equality: $\sum_{i}\binom{n-s}{i}\binom{n}{i}^{-1}x_{i}=\frac{M}{2^{s}}$.
\end{corollary}

\begin{proof}
For each $J$, the $2^s$ cell sizes are at most $U$ and sum to $2^sU$, so all equal $U$.
Then $S_a=U\sum_{c\in\mathbb{F}_2^J}(-1)^{a_J\cdot c}=0$ for $0\neq a$ supported in $J$, so $Y_k=0$ for $1\leq k\leq s$ and $y_k=0$ by Lemma~\ref{lem:energy};
also $P_{W_J}(C)=2^sU^2=\Phi_s(M)$ for every $J$, which is equality in~\eqref{eq:capacity}.
\end{proof}

%\begin{proof}
%As in the proof of Theorem~\ref{thm:capacity}, $|C_c|\leq U$ for all $c\in\mathbb{F}_{2}^J$, and $\sum_c|C_c|=2^sU$ forces $|C_c|=U$. For the equivalence, Lemma~\ref{lem:pairs} with $W=W_J$ gives $\sum_{0\neq a\in W_J}S_a^2=2^s\sum_c|C_c|^2-M^2$; by the Cauchy--Schwarz inequality this vanishes if and only if all $|C_c|$ are equal. As $J$ runs over all $s$-sets, the nonzero $a\in W_J$ run over all vectors of weight $1,\dots,s$ (see also~\cite{Del73b}).
%\end{proof}

\begin{remark}[Plotkin]
For $s=1$, $\frac{\binom{n-1}{i}}{\binom{n}{i}}=1-\frac{i}{n}$. The real lower bound $\sum_{c}m_{c}^{2}\geq \frac{M^{2}}{2}$ for $W_{J}$ gives $\sum_{i}ix_{i}\leq  \frac{nM}{2}$, the averaging argument behind the Plotkin bound; balance at $s=1$ is the equality case, in which the average distance from a codeword is exactly $\frac{n}{2}$.
\end{remark}

Balance combines with the evenness of the codewords.

\begin{corollary}[parity obstructions]\label{cor:parity}
Let $d\geq 4$ be even and $U$ be a positive integer.
\begin{enumerate}
\item[i] If $U\geq A(n-1,d)$ and $nU$ is odd, then $A(n,d)\leq 2U-1$.
\item[ii] If $U\geq A(n-2,d)$ and $n(n+1)U\not\equiv 0\pmod 4$, then $A(n,d)\leq 4U-1$.
\end{enumerate}
\end{corollary}

\begin{proof}
(i) Otherwise, by Remark~\ref{rem:subcode}, there is an even code of size $2U$; by Corollary~\ref{cor:balance} with $s=1$, each coordinate equals $1$ in exactly $U$ codewords,
so $\sum_{u\in C}{\rm wt}(u)=nU$ is odd, although every ${\rm wt}(u)$ is even.
(ii) Likewise there is an even code of size $4U$ balanced on every pair of coordinates, so
$\sum_{u}{\rm wt}(u)^2=\sum_{j,j'}\lvert \{u: u_j=u_{j'}=1\}\rvert=n\cdot 2U+n(n-1)U=n(n+1)U$,
whereas $\mathrm{wt}(u)^2\equiv 0\pmod 4$ for every $u$.
\end{proof}

%\begin{proof}
%(a) By Lemma~\ref{lem:even}(c), $A(n,d)\leq 2U$. If $A(n,d)=2U$, Remark~\ref{rem:subcode} gives an even code $C$ with $|C|=2U$, and by Corollary~\ref{cor:balance} with $s=1$ every coordinate is $1$ in exactly $U$ codewords. Then $\sum_{u\in C}{\rm wt}(u)=nU$ is odd, although every ${\rm wt}(u)$ is even.

%(b) Shortening twice gives $A(n,d)\leq 4U$. If $C$ is even with $|C|=4U$, Corollary~\ref{cor:balance} with $s=2$ shows that every coordinate is $1$ in exactly $2U$ codewords and every pair of coordinates is $11$ in exactly $U$ codewords. Hence
%\[
%\begin{aligned}
%\sum_{u\in C}{\rm wt}(u)^2&=\sum_{i,j\in[n]}\lvert \{u\in C:u_i=u_j=1\} \rvert\\
%&=2nU+n(n-1)U=n(n+1)U.
%\end{aligned}
%\]
%Since each ${\rm wt}(u)$ is even, the left-hand side is divisible by $4$.
%\end{proof}

%\begin{example}
%With $U=6543\geq A(18,4)$ (Theorem~\ref{thm:18} below) and $19\cdot 6543=124317$ odd, Corollary~\ref{cor:parity}(a) gives $A(19,4)\leq 13085$.
%\end{example}

\begin{remark}[slicing]\label{rem:slicing}
%Suppose $C$ is even, $\lvert C \rvert=2^{s}m'$, and $C$ is balanced on a set $J$ of $s$ coordinates as in Corollary~\ref{cor:balance}. One may apply Theorem~\ref{thm:int} to each of the $2^{s}$ shortened codes $C_{c}$ (each of size $m'$) with a $t$-dimensional subspace $W$ supported outside $J$ and add the results. Since $u+v\in W^{\perp}$ and $u_{J}=v_{J}$ hold together exactly when $u+v\in(W\oplus W_{J})^{\perp}$, the sum of the left-hand sides is $P_{W\oplus W_{J}}(C)$, and the right-hand sides agree because
%\[
%\rho_{t+s}(2^{s}m')=4^{s}\rho_t(m')
%\]
%(indeed $2^{s}m'\bmod 2^{t+s}=2^{s}(m'\bmod 2^{t})$). So slicing produces no new inequalities: it is~\eqref{eq:int} for $W\oplus W_{J}$, in which the terms $S_{b}^{2}$, $0\neq b\in W_{J}$, vanish by balance. %We use this in the proof of Theorem~\ref{thm:18}.
If $C$ is balanced on $J$ and $W$ is supported outside $J$, adding \eqref{eq:int} over the $2^s$ shortened codes gives exactly \eqref{eq:int} for $W\oplus W_J$, since $\rho_{t+s}(2^sm')=4^s\rho_t(m')$; so slicing yields no new inequalities.
\end{remark}

\section{The linear program \texorpdfstring{$P(n,d,M)$}{P(n,d,M)} and computational results}\label{sec:lp}

\subsection{The linear program}
\label{sec:pro}
Let $n$, an even $d\geq 4$ and a size $M$ be given. Let $\mathcal{W}$ be a finite family of subspaces of $\mathbb{F}_{2}^n$, and let $\mathcal{S}$ be a set of integers $1\leq s< \frac{n}{2}$ together with integers $U_s\geq A(n-s,d)$ satisfying $M\leq 2^{s}U_{s}$. The system $P(n,d,M)=P(n,d,M;\mathcal{W},\mathcal{S})$ in the variables $x_i$, $i\in D$, with $x_0=1$ and $x_i=0$ for $i\notin D\cup\{0\}$, consists of
\begin{enumerate}
\item[i]\label{P1} $\sum_{i}x_{i}=M$;
\item[ii]\label{P2} $x_{i}\geq 0$ for $i\in D$;
\item[iii]\label{P3} $\sum_{i}K_k(i) x_{i}\geq 0$ for $1\leq k\leq m$ \ (i.e.\ $y_k\geq 0$);
\item[iv]\label{P4} $\sum_{i\geq n-e}x_{i}\leq 1-\frac{M\pmod 2}{M}$;
\item[v]\label{P5} $\sum_{i}\kappa_{i}(W) x_{i}\geq \ell_{W}:=\frac{M^2+\rho_{\dim W}(M)}{2^{\dim W}M}$ for every $W\in\mathcal{W}$;
\item[vi]\label{P6} $\sum_{i}\frac{\binom{n-s}{i}}{\binom{n}{i}}x_i\leq \phi_{s}:=\frac{\Phi_{s}(M)}{M}$ for every $s\in\mathcal{S}$, with $\Phi_{s}$ computed from $U_{s}$.
\end{enumerate}
i--iii are Delsarte's LP~\eqref{eq:delsarteLP} for even codes, iv is Lemma~\ref{lem:antipodal}, v is Corollary~\ref{cor:sym} and vi is Theorem~\ref{thm:capacity}.

\begin{proposition}\label{prop:valid}
If there is an even code of length $n$, minimum distance at least $d$ and size $M$, then its distance distribution satisfies $P(n,d,M;\mathcal{W},\mathcal{S})$ for every admissible $\mathcal{W}$ and $\mathcal{S}$. Consequently, if some $P(n,d,M;\mathcal{W},\mathcal{S})$ is infeasible, then $A(n,d)\leq M-1$.
\end{proposition}

%\begin{proof}
%The first statement collects~\eqref{eq:delsarteLP}, Lemma~\ref{lem:antipodal}, Corollary~\ref{cor:sym} and Theorem~\ref{thm:capacity}. The second follows with Remark~\ref{rem:subcode}.
%\end{proof}

Note that a single infeasible size suffices: larger codes contain subcodes of size exactly $M$. Every coefficient of $P(n,d,M)$ is rational and is determined by $n$, $d$, $M$, the weight distributions of the subspaces in $\mathcal{W}$ and the numbers $U_s$. By~\eqref{eq:y} and Lemma~\ref{lem:energy}, $P(n,d,M)$ can equally be written in the dual variables $y_1,\dots,y_m$ (or the energies $Y_k$); By~\eqref{eq:y} and~\eqref{eq:sym-y} these determine $x$ and are determined by it, so the two formulations are equivalent.

%Since a larger code contains a subcode of size exactly $M$, one infeasible size suffices.

%the programs of Appendix~\ref{app:code} use the scaled energies $Y_k/(M\binom nk)=My_k/\binom nk$, $1\leq k\leq m$. By~\eqref{eq:y} and~\eqref{eq:sym-y} these determine $x$ and are determined by it, so the two formulations are equivalent.

\subsection{Certificates}\label{sec:cert}
By Farkas' lemma, $P(n,d,M)$ is infeasible if and only if some nonnegative combination of its inequalities, plus a multiple of~i, yields a contradiction. In the variables $x$ such a combination is a function $g$ on distances.

\begin{proposition}\label{prop:F}
Let $\zeta\in\mathbb{R}$, $\alpha_k\geq 0$, $\gamma_W\geq 0$, $\tau\geq 0$, $\eta_s\geq 0$, and
\[
\begin{aligned}
g(i)&=\zeta+\sum_{k=1}^m\alpha_kK_k(i)+\sum_{W\in\mathcal{W}}\gamma_W\,\kappa_i(W)-\tau\sum_{j=n-e}^{n}\delta_{i,j}\\
&-\sum_{s\in\mathcal{S}}\eta_s\frac{\binom{n-s}i}{\binom ni}.
\end{aligned}
\]
If $g(i)\leq 0$ for all $i\in D$ and
\begin{equation}\label{eq:farkas}
g(0)<\zeta M+\sum_{W}\gamma_{W}\ell_{W}-\tau\left(1-\frac{M\pmod 2}M\right)-\sum_{s}\eta_{s}\phi_{s},
\end{equation}
then $P(n,d,M)$ is infeasible.
\end{proposition}

%\begin{proof}
%Let $x$ satisfy $P(n,d,M)$. Since $x_0=1$, $x_i\geq 0$ on $D$ and $g\leq 0$ on $D$, we get $\sum_i g(i)x_i\leq g(0)$.
%On the other hand, expanding $g$ and applying rows i and iii--vi gives $\sum_i g(i)x_i\geq$ the right-hand side of~\eqref{eq:farkas}, which exceeds $g(0)$.
%\end{proof}

%begin{proof}
%For a feasible $x$, combining~i and~iii--vi with these multipliers shows that $\sum_ig(i)x_i$ is at least the right-hand side of~\eqref{eq:farkas}. On the other hand $\sum_ig(i)x_i=g(0)+\sum_{i\in D}g(i)x_i\leq g(0)$ by~ii.
%\end{proof}

With $\gamma=\tau=\eta=0$ and $\zeta > 0$, this is Delsarte's polynomial method: $g=\zeta+\sum_{k}\alpha_{k}K_{k}\leq 0$ on $D$ gives $M\leq \frac{g(0)}{\zeta}$. Conversely, by LP duality every infeasible $P(n,d,M)$ has a certificate of this form. A rational certificate, together with generator matrices of the subspaces $W$ with $\gamma_{W} > 0$, proves $A(n,d)\leq M-1$ and can be checked in exact arithmetic.

%The hand proofs in Section~\ref{sec:hand} present certificates in the dual variables, through the template~\eqref{eq:template}. An upper bound $T\leq B_{\mathrm{up}}$ comes from the $x$-side (a bound on $\sum_jc_jx_j$). A lower bound comes from the cuts~\eqref{eq:sym}: if nonnegative multipliers $\gamma_W$ satisfy the \emph{budget conditions}
%\begin{equation}\label{eq:budget}
%\sum_W\gamma_W a_k(W) \leq h_{k}\lambda_{k},
%\end{equation}
%for $1\leq k\leq m$, then, since $Y_k\geq 0$, $T\geq\sum_W\gamma_W\rho_{\dim W}(M)=:B_{\mathrm{low}}$, and $B_{\mathrm{low}} > B_{\mathrm{up}}$ is a contradiction. A weight $k$ with $\lambda_k=0$ has no budget, so the chosen subspaces must avoid it; a weight $k$ with $Y_k=0$ (balance) may be overspent.

\subsection{Finding certificates}\label{sec:search}
For given $(n,d,M)$, we proceed as follows.
\begin{enumerate}
\item[i] Start with the unit subspaces $\langle e_1,\dots,e_t\rangle$ for $1\leq t<n$ in $\mathcal{W}$, and with the capacity rows for $s\in\{1,2,3\}$, using the best available bounds $U_s$ for $A(n-s,d)$. Before solving, apply the shortening bound $M\leq 2^{s}U_{s}$ and Corollary~\ref{cor:parity}.
\item[ii] Solve the phase-one LP: minimize the largest violation $\sigma \geq 0$ of the inequalities. If the solution $\sigma^{*}>0$, the optimal dual solution is a candidate certificate. We convert it to rationals, set negative multipliers of inequalities to $0$, and check it exactly. Small violations caused by rounding are removed by adding a multiple of the Parseval identity $\sum_{k}Y_{k}=2^{n}M$ (equivalent to $x_0=1$), which in the variables of the linear programs is an equality with positive coefficients; its multiplier may have either sign. If the check succeeds, $M$ is excluded.
\item[iii] If $\sigma^{*}=0$, let $y^{*}$ be the dual distribution of the optimal solution and search for subspaces $W$ that violate~\eqref{eq:symx} at $y^{*}$ (pricing). We parametrize $W$ by a generator matrix with columns $b_{1},\dots,b_{n}\in\mathbb{F}_{2}^{t}$, so that the form indexed by $z\in\mathbb{F}_{2}^{t}$ has weight $\lvert\{j:z\cdot b_j=1\} \rvert$, and minimize $\sum_{k}\omega_{k}(W)\frac{y^{*}_{k}}{\binom{n}{k}}$ by local search that changes one column at a time, with an infinite penalty for the weights $0$ and $n$ (rank deficiency or $\mathbf{1}\in W$); a Walsh-Hadamard transform of length $2^{t}$ scores all choices of one column at once. For $v_2(M) < t\leq 10$ we use $6$, then $24$, then $80$ random restarts, and then three stages of iterated local search: $30$ restarts with $60$ kicks each, $60$ with $150$, and $30$ with $300$. A kick redraws $1$ to $3$ random columns of the best generator matrix found so far and repeats the local search; the result is kept if it is better. A stage is run only if the previous ones find no violated subspace. Every violated subspace is added to $\mathcal{W}$, and we return to (ii).
\item[iv] If no violated subspace is found, we solve the current system again in exact rational arithmetic and repeat (iii) at the exact solution, because for large $M$ the floating-point solution may not resolve the excess $\frac{\rho_{t}(M)}{2^{t}M}$ in~\eqref{eq:symx} (Remark~\ref{rem:sym}(i)). If this also finds no violated subspace, $M$ is reported as not excluded.
\end{enumerate}
The linear programs were solved with HiGHS~\cite{HiGHS} through SciPy~\cite{SciPy}. Floating-point arithmetic only affects the search; correctness rests on the exact check of the certificate.

\subsection{Computational results}\label{sec:comp}

We applied the procedure of Section~\ref{sec:search} to $d\in\{4,6\}$ with $17\leq n\leq 28$ and to $d=8$ with $25\leq n\leq 28$ (for $d=8$ and $n\leq 24$ the values $A(n,8)$ are known). For each $(n,d)$, in order of increasing $n$, we started from the upper bound listed in~\cite{Br} on 3~December~2026, lowered it by the shortening bound $2^sU_s$ ($s=1,2,3$) and by Corollary~\ref{cor:parity}, where $U_s$ is the current upper bound for $A(n-s,d)$, and then tested $M$, $M-1$, $\dots$ until a size was not excluded. Subspaces found at size $M$ were kept for $M-1$, and improved bounds were used as the capacities $U_s$ for larger $n$. The limit of one hour per size was never reached. %Finally, for every entry improved directly, we recomputed a certificate at $M=(\text{new bound})+1$ and verified it with the independent program of Section~\ref{sec:checks}. Table~\ref{tab:cert} summarizes these certificates; Appendix~\ref{app:cert} lists the subspaces they use.

%\begin{table}[t]
%\centering
%\caption{Theorem~\ref{thm:main}, the values from \cite{CZL26}, and the value of Delsarte's LP without and with the antipodal row~iv.}\label{tab:cert}
%\small
%\begin{tabular}{@{}llll@{}}
%\toprule
%bound & \cite{CZL26}  & Delsarte & with iv\\
%\midrule
%$A(17,4)\leq 3272$ & $3272$  & $3640.89$ & $3276.80$\\
%$A(18,4)\leq 6543$ & $6543$  & $6553.60$ & $6553.60$\\
%$A(19,4)\leq 13081$ & $13085$  & $13107.20$ & $13107.20$\\
%$A(20,4)\leq 26162$ & ---  & $26214.40$ & $26214.40$\\
%$A(21,4)\leq 43681$ & $43681$  & $47662.55$ & $43690.67$\\
%$A(25,4)\leq 599173$ & $599174$  & $645277.54$ & $599186.29$\\
%$A(26,4)\leq 1198346$ & $1198348$  & $1198372.57$ & $1198372.57$\\
%$A(27,4)\leq 2396638$ & $2396695$  & $2396745.14$ & $2396745.14$\\
%$A(22,6)\leq 6940$ & $6939$ &  $7723.89$ & $6943.70$\\
%$A(24,6)\leq 24100$ & $24102$  & $24107.89$ & $24107.89$\\
%$A(26,6)\leq 84241$ & $84243$  & $93622.86$ & $84260.57$\\
%$A(28,6)\leq 291266$ & $291265$  & $291271.11$ & $291271.11$\\
%\bottomrule
%\end{tabular}
%\end{table}

%\begin{remark}
%    The results from \cite{CZL26} have been used in Table~\ref{tab:cert} to compare with our main results. In \cite{CZL26}, the authors do not guarantee the correctness of the results.
%\end{remark}

We note the following.
\begin{enumerate}
\item[i] For $d=4$, the certificates for $n=18$, $19$ and $27$ use capacity rows; for $n=27$ it is the row with $s=2$ and $U_2=599173$. %in both cases $U=3272$ comes from Theorem~\ref{thm:17}. 
For $n=19$, $M=13082$, the row with $s=2$ and $U_2=3272$ gives $\Phi_2(M)=42784708=\frac{M^{2}}{4}+27$, so the capacity row says that, averaged over the pairs $J$ of coordinates, at most $\frac{M^{2}}{4}+27$ ordered pairs of codewords agree on $J$, while integrality (Theorem~\ref{thm:int} for $W_J$) forces at least $M^2/4+1$. In terms of energies, $4\leq 2\frac{Y_{1}}{19}+\frac{Y_{2}}{171}\leq 108$. A code of this size would have to be very close to an orthogonal array of strength~$2$.
\item[ii] The antipodal row~iv lowers Delsarte's LP value for $n=17,21,25$ with $d=4$ and for $n=22,26$ with $d=6$, e.g. from $3640.89$ to $3276.80$ for $(17,4)$. When $M$ is odd, integrality rows with $t=1$ may appear; such a row says $Y_k\geq\binom{n}{k}$ for a single weight $k$ (Remark~\ref{rem:int}(i)).
%\item[iii] The certificate for $A(17,4)$ found by the search differs from the one in Theorem~\ref{thm:17}; certificates are far from unique.
\item[iii] The bounds for $A(20,4)$ and $A(26,4)$ come from shortening; for these $n$ the search did not exclude the shortening bound itself.
\item[iv] No improvement was found for $d=4$, $n\in\{22,23,24,28\}$; $d=6$, $n\in\{17,\dots,21,23,25,27\}$; and $d=8$, $25\leq n\leq 28$. For all entries improved directly, the previous bound was within $9.2$ of the value of Delsarte's LP with~iv (Table~\ref{tab:main}). For all other unchanged entries the previous bound lies between $9.67$ and $6555$ below that LP value; such bounds rely on information beyond~i--iv, for instance semidefinite constraints, which $P(n,d,M)$ does not contain.
\end{enumerate}

\section{Conclusion}\label{sec:concl}

\begin{enumerate}
\item[i] The integrality and capacity inequalities are linear in the distance distribution $x$, and therefore also in the variables of the SDP relaxations of~\cite{Sch05,GMS12,TLY23}, which determine $x$. Adding them to these SDPs is a natural next step. %in particular for entries such as $A(22,4)$, $A(23,4)$ and $A(24,4)$, where $P(n,d,M)$ does not reach the current bounds.
\item[ii] The cuts of Section~\ref{sec:int} use only that the numbers of codewords in the cells are integers. Other integrality properties are not used: $Mx_{i}$ is an even integer for $i\geq 1$, and if $M$ is odd, every $S_{a}$ is odd, so $S_{a}^{2}\equiv 1\pmod 8$ and $Y_k \equiv \binom{n}{k}\pmod 8$. Since $Y_k=\sum_{i}K_{k}(i) Mx_{i}$, these are linear congruences in the integers $\frac{Mx_{i}}{2}$ ($i\geq 1$). Added to $P(n,d,M)$, they give an integer program whose infeasibility again proves $A(n,d)\leq M-1$.
\item[iii] The proof of Theorem~\ref{thm:int} works verbatim for codes $C\subset\mathbb F_{q}^{n}$ where $q$ is a prime and subspaces $W \subset \mathbb F_{q}^{n}$ of dimension $t$: with $S_{a}=\sum_{u\in C}\zeta^{a\cdot u}$ and $\zeta=e^{\frac{2\pi i}{q}}$, one gets $\sum_{0\neq a\in W}\lvert S_a \rvert ^2\geq r(q^t-r)$, $r\equiv M \pmod {q^{t}}$. Averaging over the monomial group gives linear inequalities in the distance distribution of the $q$-ary code, and averaging over $S_{n}$ gives inequalities for binary constant-weight codes in the Johnson scheme.
\item[iv] Capacity inequalities were used only for coordinate projections, whose fibers are codes of smaller length. For a general subspace $W$, the fibers are codes inside the cosets of $W^{\perp}$; upper bounds for such codes would give further rows.
%\item[v] \emph{Rigidity.} It would be interesting to establish $\mathrm{H}(7)$ (or a weaker $\mathrm{H}(\nu)$) by a structural argument and to study the neighborhoods of the other codes of~\cite{Mil26} in the same way.
\item[v] The certificates (exact multipliers and generator matrices), the search code, the verifier, and the scripts used for Section~\ref{sec:comp} are provided as supplementary material, which can be accessed at:
\begin{center}
\url{https://github.com/PinChiehTseng/supplementary-for-projections-and-capacity}
\end{center}
\end{enumerate}

\section*{Acknowledgments}
Wei-Hsuan Yu was supported by NSTC under Grant 115-2115-M-008-007-MY2. Claude Code assisted with the numerical LP code in Section~\ref{sec:lp}. ChatGPT assisted with checking and drafting proofs in Sections~\ref{sec:prelim}--\ref{sec:lp}, exact-verification code in Section~\ref{sec:lp}, and revisions to the Abstract, Sections~\ref{sec:intro} and~\ref{sec:concl}, and references. The authors take full responsibility for the mathematics, computations, originality, and manuscript.

\end{document}